\documentclass{ifacconf}

\usepackage{natbib}        
\usepackage[dvipsnames]{xcolor}
\usepackage{arydshln}
\usepackage{graphicx} 
\usepackage{amsmath}
\usepackage{amssymb}
\usepackage{mathtools}
\mathtoolsset{showonlyrefs=true}  
\usepackage{xcolor}
\usepackage{algorithm, algpseudocode}

\newtheorem{theorem}{Theorem}
\newtheorem{corollary}{Corollary}
\newtheorem{proposition}{Proposition}
\newtheorem{lemma}{Lemma}

\newtheorem{assumption}{Assumption}
\newtheorem{remark}{Remark}

\newif\ifextended
\extendedtrue
\newcommand{\proofloc}[1]{\textit{Proof.} \ifextended The proof is given in Appendix~\ref{#1}.\else Omitted for space; see the extended version.\fi}
\newcommand{\proofidea}[2]{\textit{Proof.} \ifextended The proof is given in Appendix~\ref{#1}.\else The proof is omitted for space; see the extended version.\fi{} #2}

\allowdisplaybreaks
\newcommand{\sh}[1]{\textcolor{RedViolet}{[#1]\raise 0.5ex \hbox{\footnotesize{SH}}}}

\newcommand{\new}[1]{\textcolor{red}{#1}}
\newenvironment{newpart}{\color{red}}{}
\renewcommand{\new}[1]{#1}

\newcommand{\mk}[1]{\textcolor{red}{#1}}
\newenvironment{mkpart}{\color{red}}{}
\renewcommand{\mk}[1]{#1}
\renewenvironment{mkpart}{}{}

\begin{document}
\begin{frontmatter}

\title{Stability and Equilibrium Selection in Receding Horizon Linear-Quadratic Games}

\author[EPFL]{Giulio Salizzoni\thanksref{footnoteinfo}}
\author[ETH]{Sophie Hall}
\author[Empa]{Benita Nortmann}
\author[EPFL]{Maryam Kamgarpour}

\thanks[footnoteinfo]{Giulio Salizzoni is gratefully supported by the Swiss National Science Foundation, grant number 207984, and the ERC grant CONCISE, grant number 101232044.}

\address[EPFL]{SYCAMORE Lab, EPFL, Lausanne, Switzerland}
\address[ETH]{Automatic Control Laboratory (IfA), ETH Z\"urich, Switzerland}
\address[Empa]{Urban Energy Systems Lab, Empa, Switzerland}

\begin{abstract}
Receding horizon games repeatedly solve finite-horizon Nash equilibrium problems, extending model predictive control to dynamic games. For unconstrained linear-quadratic games, we show that, unlike in single-agent control, longer horizons need not stabilize the closed loop: the Riccati recursion may fail to converge although stabilizing infinite-horizon equilibria exist, or converge to a non-stabilizing solution when the algebraic Riccati equation has no stabilizing solution. Under spectral and nondegeneracy conditions on the game data and terminal cost, we prove exponential stability for every sufficiently long horizon and, with an adaptive terminal condition, for any horizon. Numerically, open-loop and state-feedback formulations may differ in convergence and in the equilibria reached.
\end{abstract}


\end{frontmatter}

\section{Introduction}

Model predictive control approximates an infinite-horizon optimal control problem by repeatedly solving a finite-horizon one from the current state and applying only the first input. A sufficiently long horizon, or a suitably designed terminal cost, guarantees closed-loop stability, and the finite-horizon solution recovers the infinite-horizon optimum as the horizon grows \citep{mayne2000constrained,rawlings2017model}. Receding horizon games extend this principle to multiple self-interested agents: at each time step, the agents solve a finite-horizon dynamic game and apply only the first input \citep{hall2022receding,hall2025stability}. They have been used in autonomous driving and racing \citep{fisac2019hierarchical}, interactive motion planning \citep{fridovichkeil2020efficient}, and energy systems \citep{kirsch2025distributed}.

Their theoretical properties, however, are not yet well understood. Whereas for a single-agent closed loop guarantees follow under mild assumptions, stability in games has been established only under additional structural assumptions on the problem: a potential-game structure \citep{hall2022receding}, dissipativity and monotonicity of the underlying generalized game \citep{hall2025stability}, or knowledge of an infinite-horizon equilibrium whose exact cost-to-go serves as a terminal cost \citep{benenati2025linear}.

We address two questions this literature leaves open. The first concerns horizon extension: in the single agent setting, enlarging the horizon stabilizes the closed loop under a mild controllability condition, without any structural assumption \citep{primbs2000feasibility,jadbabaie2001unconstrained}. Whether a sufficiently long horizon likewise stabilizes a game is our first question. The second concerns which infinite-horizon solution the scheme approximates. A single-agent problem may admit several infinite-horizon optima, but they all attain the same optimal cost, whereas an infinite-horizon game may possess several Nash equilibria \citep{freiling1999discrete,salizzoni2024nash} differing both in total cost and in how that cost is distributed among the agents. 
For linear state-feedback equilibria, \citet{salizzoni2025bridging} studies which infinite-horizon equilibria the finite-horizon recursion recovers and how terminal costs select among them. In the open-loop case, which equilibrium the scheme approximates, and whether the designer can steer it toward a chosen one, remains open.

As a first step toward constrained games, we study both questions for unconstrained LQ games, for three reasons. First, Riccati equations characterize finite- and infinite-horizon Nash equilibria explicitly \citep{freiling1999discrete, basar1999dynamic}, so the effects of horizon truncation and terminal costs can be analyzed. Second, LQ games already exhibit, without constraints, the phenomena that separate games from optimal control. Third, in some constrained games the generalized Nash equilibrium is the unconstrained one plus a constraint-induced term (\citealp{reddy2015open} for open-loop and \citealp{ren2025chance} for linear state-feedback equilibria).

\textbf{Contributions.} Our results center on the backward coupled open-loop Riccati recursion (Section~\ref{sec:LQ}) that generates the finite-horizon equilibria.
\begin{itemize}
  \item \emph{Horizon extension may fail.} Even when each $(A,B^i)$ is controllable and $Q^i \succ 0$, a longer horizon need not stabilize the closed loop: the recursion may fail to converge although stabilizing infinite-horizon equilibria exist (Example~1), or converge to a non-stabilizing solution when none exists, destabilizing a stable system (Example~2).
  \item \emph{Spectral stability guarantees.} We give spectral conditions for the nonexistence and uniqueness of stabilizing solutions (Lemma~\ref{lem:count}) and make the convergence result of \citet{freiling1999discrete} quantitative. When the dichotomic solution exists and is stabilizing, the closed loop is exponentially stable for every sufficiently long horizon, and for any horizon with an adaptive terminal condition; when its closed-loop spectral radius exceeds one, it is unstable for every sufficiently long horizon (Theorem~\ref{thm:rate}).
  \item \emph{Open loop versus state feedback.} In numerical examples, either the open-loop or the state-feedback recursion may converge while the other does not and, when both converge, they may reach equilibria with different total costs and cost distributions (Section~\ref{sec:approx}).
\end{itemize}

\section{Open-loop Nash equilibria in LQ games}
\label{sec:LQ}

We consider $N$ agents interacting through the discrete-time linear system
\begin{equation}
x_{t+1} = A x_t + \sum_{i=1}^N B^i u_t^i, \quad x_0 \in \mathbb{R}^n,
\label{eq:dynamics}
\end{equation}
where $x_t \in \mathbb{R}^n$ is the state, $u_t^i \in \mathbb{R}^{m^i}$ is the input of agent $i \in \{1, \dots, N\}$, and $A \in \mathbb{R}^{n \times n}$, $B^i \in \mathbb{R}^{n \times m^i}$ are the system and input matrices.

\subsection{Finite-horizon open-loop Nash equilibria} \label{subsec:finite}

Given an initial state $x_0$, agent $i$ minimizes the cost
\begin{equation}
J_T^i(x_0, u^i, u^{-i})
=
\sum_{t=0}^{T-1}
\left(
x_t^\top Q^i x_t + (u_t^i)^\top R^i u_t^i
\right)
+ x_T^\top Q^i_f x_T,
\label{eq:finite-cost}
\end{equation}
where $Q^i \succeq 0$, $R^i \succ 0$, and $Q^i_f \succeq 0$, $u^i = (u_0^i, \dots, u_{T-1}^i)$ is the open-loop input sequence of agent $i$, and $u^{-i}$ collects those of the other agents. In this open-loop structure, the most common in receding horizon games \citep{hall2022receding}, each agent commits at the initial time to its entire input sequence. The sequences $\{u^{i,\star}\}_{i=1}^N$ form an open-loop Nash equilibrium if $J_T^i(x_0, u^{i,\star}, u^{-i,\star}) \le J_T^i(x_0, u^i, u^{-i,\star})$ for every agent $i$ and every $u^i \in \mathbb{R}^{m^i \times T}$.

By the maximum principle for LQ games \citep{freiling1999discrete}, input sequences form an open-loop Nash equilibrium if and only if, for each agent $i$, there is a costate sequence $\{\psi_t^i\}_{t=0}^T$, $\psi^i_t \in \mathbb{R}^n$, such that, along the trajectory of \eqref{eq:dynamics},
\begin{align}
\psi_T^i &= Q^i_f x_T , \quad \psi_t^i = Q^i x_t + A^\top \psi_{t+1}^i, \label{eq:costate}\\
u_t^i &= - (R^i)^{-1} (B^i)^\top \psi_{t+1}^i,
\label{eq:ol-control}
\end{align}
for $t \in \{0,\dots,T-1\}$; sufficiency holds because the cost of agent $i$ is strictly convex in its own input sequence. Together with \eqref{eq:dynamics}, these conditions form a linear two-point boundary value problem, with the state given at the initial time and the costates at the final time, which couples all time steps and all agents.

The coupling is resolved if the costates are linear in the state. Following \citet{freiling1999discrete}, an open-loop Nash equilibrium admits a \emph{synthetic feedback representation} if, for each agent $i$ and time $t \in \{0,\dots,T\}$, there is $P_t^i \in \mathbb{R}^{n \times n}$ with $\psi_t^i = P_t^i x_t$. We stack the agents' matrices as $\mathbf{P}_t := (P_t^1, \dots, P_t^N) \in (\mathbb{R}^{n \times n})^N$ and, for $\mathbf{P} = (P^1,\dots,P^N)$, define
\begin{align}
\Lambda(\mathbf{P}) &:= I + \textstyle\sum_{j=1}^N S^j P^j, \quad S^j := B^j (R^j)^{-1} (B^j)^\top, \nonumber\\
K^i(\mathbf{P}) &:= (R^i)^{-1} (B^i)^\top P^i \Lambda(\mathbf{P})^{-1} A, \label{eq:gain}\\
A_{\mathrm{cl}}(\mathbf{P}) &:= A - \textstyle\sum_{i=1}^N B^i K^i(\mathbf{P}) = \Lambda(\mathbf{P})^{-1} A, \nonumber
\end{align}
whenever $\Lambda(\mathbf{P})$ is invertible. Substituting $\psi_{t+1}^i = P_{t+1}^i x_{t+1}$ into \eqref{eq:ol-control} and \eqref{eq:dynamics} gives the input and the state along the equilibrium,
\begin{equation}
\label{eq:synthetic-feedback}
u_t^i = - K^i(\mathbf{P}_{t+1})\, x_t, \qquad x_{t+1} = A_{\mathrm{cl}}(\mathbf{P}_{t+1})\, x_t,
\end{equation}
and \eqref{eq:costate} becomes the coupled Riccati recursion
\begin{align}
\label{eq:riccati-finite}
&P_T^i = Q^i_f, \\
&P_t^i = Q^i + A^\top P_{t+1}^i \Lambda(\mathbf{P}_{t+1})^{-1} A , \quad t \in \{0,\dots,T-1\}. \nonumber
\end{align}

\begin{assumption}[Well-posedness] \label{ass:invertibility}
The matrix $\Lambda(\mathbf{P}_t)$ is invertible for every $t \in \{1, \dots, T\}$, with the matrices $\mathbf{P}_t$ being those generated by \eqref{eq:riccati-finite}.
\end{assumption}
Under Assumption~\ref{ass:invertibility}, a backward induction on \eqref{eq:costate} shows that every solution of the boundary value problem satisfies $\psi_t^i = P_t^i x_t$, so the game \eqref{eq:dynamics}-\eqref{eq:finite-cost} has, for every $x_0$, a unique open-loop Nash equilibrium, given by \eqref{eq:synthetic-feedback} \citep[Theorem 6.2]{basar1999dynamic}. The assumption holds for generic game data and is checked while computing \eqref{eq:riccati-finite}.

\subsection{Infinite-horizon open-loop Nash equilibria} \label{subsec:infinite}

In the infinite-horizon game, which the receding horizon scheme approximates, agent $i$ minimizes
\begin{equation}
J^i(x_0, u)
=\sum_{t=0}^{\infty} \left(
x_t^\top Q^i x_t + (u_t^i)^\top R^i u_t^i
\right).
\label{eq:infinite-cost}
\end{equation}
An infinite-horizon open-loop Nash equilibrium is defined as in the finite-horizon case, with the added requirement that $\lim_{t \to \infty} x_t = 0$. Following \cite[Definition 2.2
]{monti2023feedback}, admissible unilateral deviations are restricted to input sequences with finite cost whose induced state converges to zero, with the other agents’ input sequences held fixed. Its input sequences admit in general no finite representation; the equilibrium becomes computable through a synthetic feedback representation obtained from the stationary counterpart of \eqref{eq:riccati-finite} \citep{freiling1999discrete, monti2023feedback},
\begin{equation} \label{eq:ol_NE_P_IH}
    P^i = Q^i + A^\top P^i \Lambda(\mathbf{P})^{-1} A, \quad  \forall \; i \in \{1, \dots, N\}.
\end{equation}
A solution $\mathbf{P}$ of \eqref{eq:ol_NE_P_IH} is \emph{stabilizing} if $\rho(A_{\mathrm{cl}}(\mathbf{P})) < 1$, where $\rho(\cdot)$ denotes the spectral radius. It then defines an infinite-horizon open-loop Nash equilibrium, with inputs $u^i_t = - K^i(\mathbf{P}) x_t$ and closed loop $x_{t+1} = A_{\mathrm{cl}}(\mathbf{P}) x_t$. Sufficiency follows by convexity and summation by parts: the boundary term vanishes because the equilibrium costate \(\psi_t^{i,\star}=P^i x_t^\star\) and every admissible state deviation converge to zero. This law reproduces the open-loop input sequences along the equilibrium trajectory, but it is not an equilibrium in state-feedback strategies \citep[Remark 4.14]{monti2023feedback}. Unlike in the single-agent case, \eqref{eq:ol_NE_P_IH} may have several solutions, several of which can be stabilizing \citep[Rem.~1]{freiling1999discrete}. 

\section{Achieving Stability with Receding Horizon Games}
\label{sec:stability}

At each time $t$, the receding horizon game (Algorithm~\ref{alg:rhg}) computes the open-loop Nash equilibrium of \eqref{eq:dynamics}-\eqref{eq:finite-cost} with horizon $T = H$ from the current state $x_t$, applies its first input, and repeats from $x_{t+1}$. We write the right-hand side of \eqref{eq:riccati-finite} as the map $f : \mathcal{D} \to (\mathbb{R}^{n\times n})^N$,
\begin{equation} \label{eq:f}
f(\mathbf{P}) := \bigl( Q^i + A^\top P^i \Lambda(\mathbf{P})^{-1} A \bigr)_{i=1}^N ,
\end{equation}
with domain $\mathcal{D} := \{ \mathbf{P} \in (\mathbb{R}^{n\times n})^N : \det \Lambda(\mathbf{P}) \neq 0 \}$. With $T = H$ and $\mathbf{Q}_f := (Q_f^1,\dots,Q_f^N)$, \eqref{eq:riccati-finite} gives $\mathbf{P}_{H-k} = f^k(\mathbf{Q}_f)$, and the solutions of \eqref{eq:ol_NE_P_IH} are the fixed points of $f$. With the fixed terminal condition, by \eqref{eq:synthetic-feedback}, the first input is computed from $\mathbf{P}_1 = f^{H-1}(\mathbf{Q}_f)$, which does not depend on $x_t$ and is computed once, offline, and Algorithm~\ref{alg:rhg} results in the linear time-invariant closed loop
\begin{equation} \label{eq:cl-fixed}
x_{t+1} = A^{\mathrm{cl},H} x_t, \qquad A^{\mathrm{cl},H} := A_{\mathrm{cl}}\bigl(f^{H-1}(\mathbf{Q}_f)\bigr).
\end{equation}
We ask two questions. \emph{(Q1)} Is \eqref{eq:cl-fixed} exponentially stable, i.e., is $\rho(A^{\mathrm{cl},H}) < 1$? \emph{(Q2)} As $H$ grows, does $A^{\mathrm{cl},H}$ converge to $A_{\mathrm{cl}}(\mathbf{P})$ for a stabilizing solution $\mathbf{P}$ of \eqref{eq:ol_NE_P_IH}, i.e., for an infinite-horizon open-loop Nash equilibrium? For a single agent with $(A,B)$ stabilizable and $(A,Q)$ detectable, both answers are positive, since the Riccati recursion converges to the stabilizing solution of the algebraic Riccati equation.

\begin{algorithm}[t]
\caption{Receding horizon game}
\label{alg:rhg}
\begin{algorithmic}[1]
\State \textbf{Input:} horizon $H \geq 1$, terminal cost $\mathbf{Q}_f$
\State $\mathbf{P}_f^{(0)} \gets \mathbf{Q}_f$
\For {$t = 0, 1, 2, \dots$}
      \State Measure $x_t$ and solve \eqref{eq:costate}-\eqref{eq:ol-control} with horizon $H$, initial state $x_t$ and $\psi_H^i = P_f^{i,(t)} x_H$, obtaining $\mathbf{P}_0, \dots, \mathbf{P}_H$ from \eqref{eq:riccati-finite}
      \State Apply the first input: $u^i_t = - K^i(\mathbf{P}_1)\, x_t$
      \State \label{line:adapt} \textbf{Fixed:} $\mathbf{P}_f^{(t+1)} \gets \mathbf{Q}_f$; \ \textbf{adaptive:} $\mathbf{P}_f^{(t+1)} \gets \mathbf{P}_0$
\EndFor
\end{algorithmic}
\end{algorithm}

\subsection{Horizon extension may fail to stabilize} \label{subsec:horizon}

If $f^k(\mathbf{Q}_f)$ converges to a stabilizing solution of \eqref{eq:ol_NE_P_IH}, both answers are positive for every sufficiently long horizon (Proposition~\ref{prop:horizon} below). Otherwise, the sequence either does not converge (Example~1) or converges to a non-stabilizing solution (Example~2), even under the conditions under which the single-agent recursion converges.

\begin{figure}[ht]
    \centering
    \includegraphics[width=0.98\linewidth]{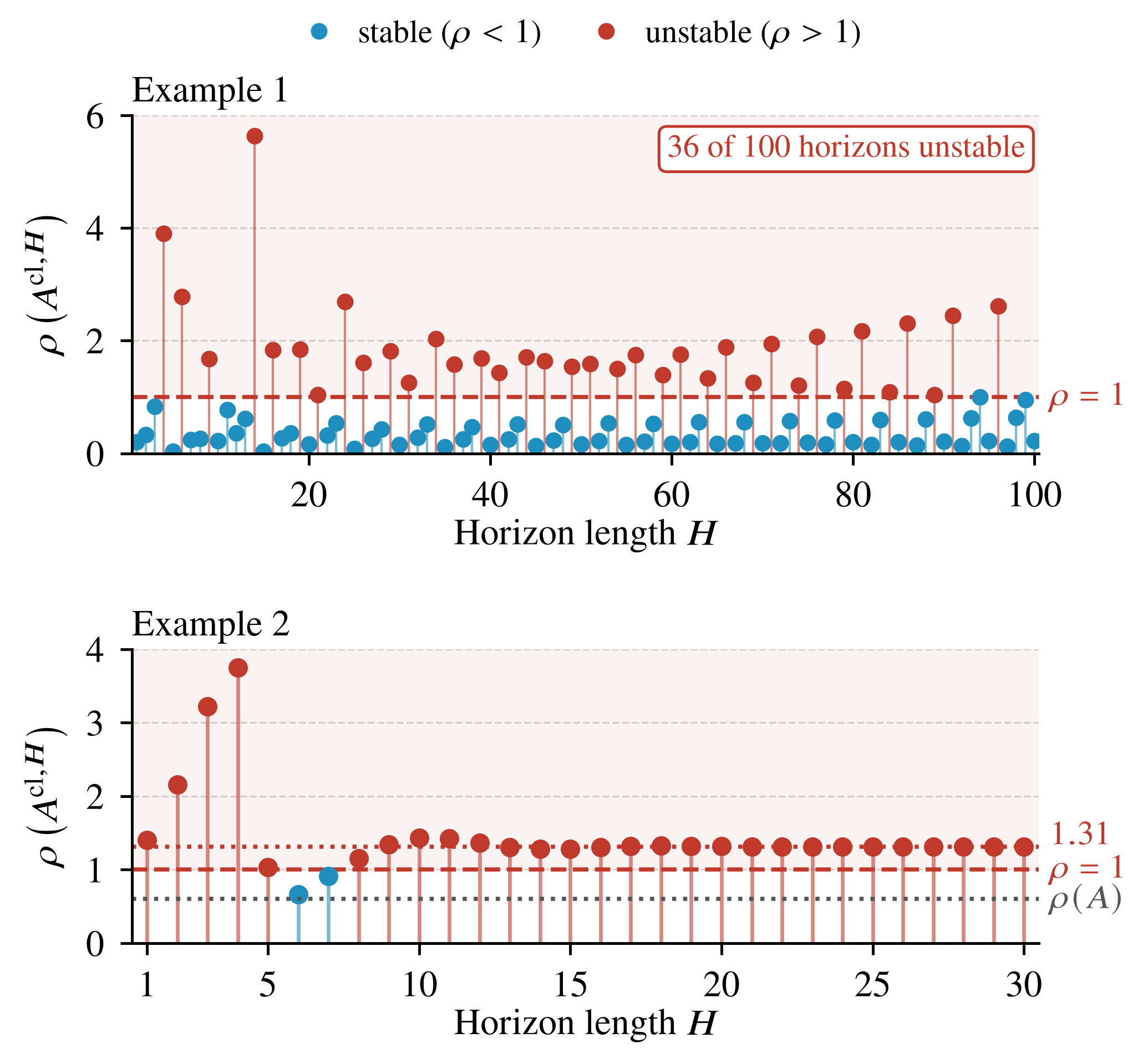}
    \caption{Spectral radius $\rho(A^{\mathrm{cl},H})$ versus the horizon $H$ for Example 1 (Top) and Example 2 (Bottom).}
    \label{fig:erratic}
\end{figure}

\textbf{Example 1.} Consider the two-player game with $n = 2$ in \ifextended Table~\ref{tab:games}\else the extended version\fi. Each pair $(A,B^i)$ is controllable, $Q^i \succ 0$, and \eqref{eq:ol_NE_P_IH} has two stabilizing solutions, yet the recursion does not converge numerically. For $Q_f^1 = \mathrm{diag}(2,1)$ and $Q_f^2 = 2I$, the closed loop \eqref{eq:cl-fixed} is unstable for $36$ of the horizons $H = 1,\dots,100$, interleaved with stable ones (Fig.~\ref{fig:erratic}, top), and for $31\%$ of the horizons up to $10^6$, so numerically no threshold $\bar H$ separates stable from unstable horizons (Remark~\ref{rem:nonsep}).

\textbf{Example 2.} Consider the two-player game with $n = 2$ in \ifextended Table~\ref{tab:games}\else the extended version\fi. Each pair $(A,B^i)$ is controllable, $Q^i \succ 0$, and $A$ has eigenvalues $0.2$ and $0.6$, so the system is stable without inputs. Yet, from $Q_f^i = Q^i$, the recursion converges to a non-stabilizing solution of \eqref{eq:ol_NE_P_IH}, and the closed loop is stable only for $H = 6$ and $H = 7$ (Fig.~\ref{fig:erratic}, bottom). By Lemma~\ref{lem:count} below, \eqref{eq:ol_NE_P_IH} has no stabilizing solution for this game, so the game has no infinite-horizon open-loop Nash equilibrium with a synthetic feedback representation.

Without convergence, a stabilizing horizon may still exist, as in Fig.~\ref{fig:erratic}, but it has to be found by checking each horizon.

\begin{proposition}[Stability from a long horizon]\label{prop:horizon}
Assume that $f^k(\mathbf{Q}_f) \in \mathcal{D}$ for every $k \ge 0$, i.e., Assumption~\ref{ass:invertibility} holds for every horizon $T$, and that $\lim_{k\to\infty} f^k(\mathbf{Q}_f) = \mathbf{P}^\star$, with $\mathbf{P}^\star$ a stabilizing solution of \eqref{eq:ol_NE_P_IH}. Then $A^{\mathrm{cl},H} \to A_{\mathrm{cl}}(\mathbf{P}^\star)$ as $H \to \infty$, and there exists $\bar H$ such that the closed-loop system \eqref{eq:cl-fixed} is exponentially stable for every $H \geq \bar H$.
\end{proposition}
\proofloc{subsec:app_proof_prop1}

\subsection{Conditions for convergence of the open-loop Riccati recursion} \label{subsec:dichotomic}

We now give conditions under which the hypothesis of Proposition~\ref{prop:horizon} holds. Following \citet{freiling1999discrete}, the solutions of \eqref{eq:ol_NE_P_IH} are characterized through the eigenvectors of a matrix $M_{\mathrm{Na}}$ built from the game data, and the recursion \eqref{eq:riccati-finite} amounts to repeated multiplication by $M_{\mathrm{Na}}$, so its convergence is governed by a gap between the moduli of the eigenvalues of $M_{\mathrm{Na}}$. Since $M_{\mathrm{Na}}$ involves $A^{-1}$, we assume the following.

\begin{assumption} \label{ass:A}
The matrix $A$ is invertible.
\end{assumption}

Under Assumption~\ref{ass:A}, the following matrix is well defined:
{\small\setlength{\arraycolsep}{2pt}
\begin{align*}
    M_{\mathrm{Na}} = \begin{bmatrix}
        A^{-1} & A^{-1} S^1 & \dots & A^{-1} S^N \\
        Q^1 A^{-1} & A^\top + Q^1 A^{-1} S^1 & \dots & Q^1 A^{-1} S^N \\
        \vdots & \vdots & \ddots & \vdots \\
        Q^N A^{-1} & Q^N A^{-1} S^1 & \dots & A^\top + Q^N A^{-1} S^N
    \end{bmatrix}.
\end{align*}}
By \citet[Theorem~1]{freiling1999discrete}, $\mathbf{P} \in \mathcal{D}$ is a solution of \eqref{eq:ol_NE_P_IH} if and only if the columns of the matrix obtained by stacking $I, P^1, \dots, P^N$ span an invariant subspace of $M_{\mathrm{Na}}$, and the restriction of $M_{\mathrm{Na}}$ to it is then $A_{\mathrm{cl}}(\mathbf{P})^{-1}$. Each solution thus selects $n$ of the $(N+1)n$ eigenvalues of $M_{\mathrm{Na}}$, and the eigenvalues of $A_{\mathrm{cl}}(\mathbf{P})$ are their inverses.

\begin{lemma}[Stabilizing solutions] \label{lem:count}
Let Assumption~\ref{ass:A} hold, and let $\nu$ be the number of eigenvalues of $M_{\mathrm{Na}}$ of modulus larger than one, counted with algebraic multiplicity. If $\nu < n$, no solution of \eqref{eq:ol_NE_P_IH} is stabilizing. If $\nu = n$, at most one solution is stabilizing.
\end{lemma}
\proofloc{subsec:app_proof_lem1}

Let $\{\lambda_i\}_{i=1}^{(N+1)n}$ denote the eigenvalues of $M_{\mathrm{Na}}$, ordered such that $|\lambda_1| \leq |\lambda_2| \leq \cdots \leq |\lambda_{(N+1)n}|$, and $\{v_i\}_{i=1}^{(N+1)n}$ the corresponding (generalized) eigenvectors, collected in the matrix $V$. The matrix $M_{\mathrm{Na}}$ is \emph{dichotomically separable} if $|\lambda_{Nn}| < |\lambda_{Nn+1}|$. If, in addition, the $n$-dimensional matrix $X$ defined by
\begin{align} \label{eq:X}
    \begin{pmatrix}
        X \\ \Psi_1 \\ \dots \\ \Psi_N
    \end{pmatrix} = \begin{bmatrix}
        v_{Nn+1}, \dots, v_{(N+1)n}
    \end{bmatrix}
\end{align}
is invertible, then $\mathbf{P}_{\mathrm{dicho}} = (\Psi_1 X^{-1}, \dots, \Psi_N X^{-1})$ is a solution of \eqref{eq:ol_NE_P_IH}, referred to as the \emph{dichotomic solution} \citep{freiling1999discrete}. If $\nu = n$ and $X$ is invertible, $M_{\mathrm{Na}}$ is automatically dichotomically separable, and $\mathbf{P}_{\mathrm{dicho}}$ is the unique stabilizing solution of Lemma~\ref{lem:count}.

The dichotomic solution is the one that the recursion selects: by \citet[Theorem~4]{freiling1999discrete}, $f^k(\mathbf{Q}_f) \to \mathbf{P}_{\mathrm{dicho}}$ for every terminal cost $\mathbf{Q}_f$ in the generalized basin of attraction $\mathrm{GB}(\mathbf{P}_{\mathrm{dicho}})$ for which the sequence is defined, i.e., such that the last $n$ rows of $V^{-1}$ times the stack of $I, Q_f^1, \dots, Q_f^N$ are linearly independent. The complement of the basin is the zero set of a polynomial in the entries of $\mathbf{Q}_f$. If this polynomial does not vanish identically on symmetric matrices, which holds at $\mathbf{Q}_f = \mathbf{Q}$ for all the separable games in this paper, the complement has measure zero, and every other solution is reached only from a measure-zero set of terminal costs.

\begin{remark}[Non-separable games] \label{rem:nonsep}
As in the proof of \citet[Theorem~4]{freiling1999discrete}, the column space of the stack of $I$ and the components of $f^k(\mathbf{Q}_f)$ is the image under $M_{\mathrm{Na}}^k$ of the one obtained from $\mathbf{Q}_f$. The recursion is thus a block version of the power method with $M_{\mathrm{Na}}$, which converges when the $n$ largest eigenvalues are separated in modulus from the others, i.e., when $M_{\mathrm{Na}}$ is dichotomically separable, and $\mathbf{Q}_f \in \mathrm{GB}(\mathbf{P}_{\mathrm{dicho}})$. Without this separation, the recursion need not converge. In Example~1, the eigenvalues $\lambda_{Nn}$ and $\lambda_{Nn+1}$ are complex conjugates with the same modulus $1.857$\ifextended{} (Table~\ref{tab:games})\fi, so the game is not dichotomically separable, and numerically the recursion does not converge.\ifextended{} Fig.~\ref{fig:dichotomic} in the Appendix reports how often separability fails among random games.\fi
\end{remark}

\begin{figure*}[ht]
    \centering
    \includegraphics[width=0.75\textwidth]{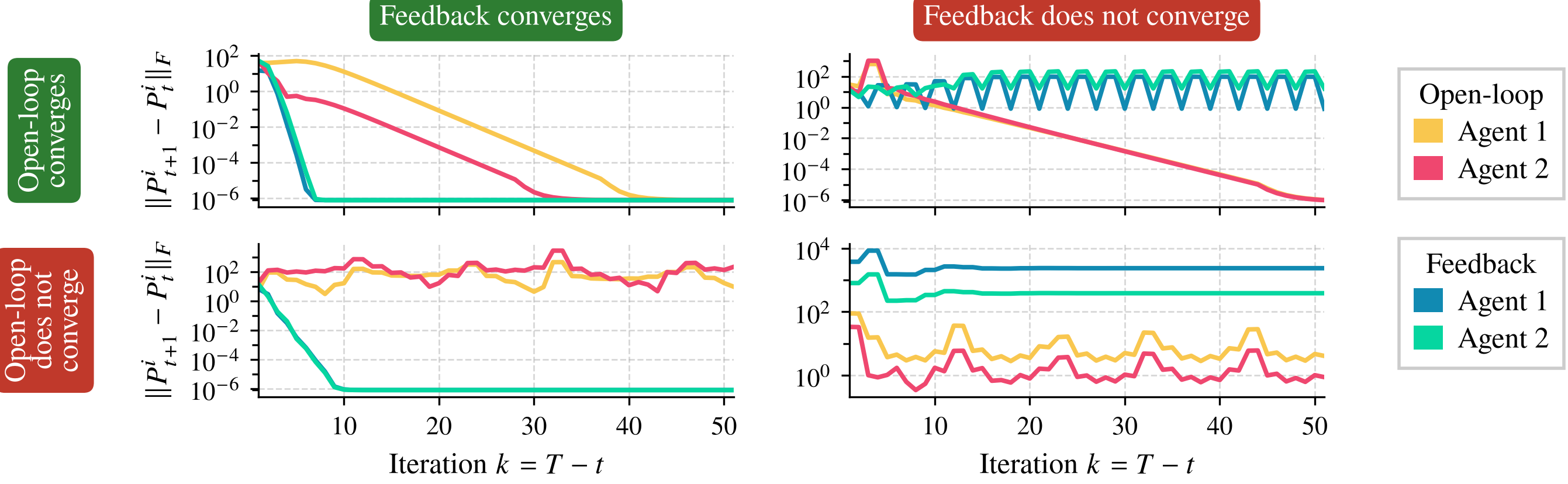}
\vspace{-0.3cm}    \caption{Convergence of the open-loop~\eqref{eq:riccati-finite} and feedback backward Riccati recursions for four two-player games\ifextended{} (Table~\ref{tab:games})\fi. Rows distinguish whether the open-loop iteration converges, columns whether the feedback one does.     }
    \label{fig:convergences}
\end{figure*}

\begin{assumption}[Dichotomic solution]
\label{ass:stabilizing_dichotomy}
The matrix $M_{\mathrm{Na}}$ is dichotomically separable, the matrix $X$ defined in \eqref{eq:X} is invertible, $\mathbf{Q}_f \in \mathrm{GB}(\mathbf{P}_{\mathrm{dicho}})$, and $f^k(\mathbf{Q}_f) \in \mathcal{D}$ for every $k \geq 0$.
\end{assumption}
The last condition is assumed as in \citet[Theorem~4]{freiling1999discrete} and is checked while computing the recursion; the others follow from the eigenvectors of $M_{\mathrm{Na}}$.

\begin{theorem}[Long-horizon behavior]
\label{thm:rate}
Let Assumptions~\ref{ass:A} and~\ref{ass:stabilizing_dichotomy} hold and define
\[
\delta := \frac{|\lambda_{Nn}|}{|\lambda_{Nn+1}|} \in (0,1),
\quad A_\star := A_{\mathrm{cl}}(\mathbf{P}_{\mathrm{dicho}}),
\]
so that $\rho(A_\star) = 1/|\lambda_{Nn+1}|$. Then the following hold.

\emph{(a) Convergence rate.} For every $\bar\delta\in(\delta,1)$ there is $C_{\bar\delta}>0$ such that
\[
\bigl\| f^k(\mathbf{Q}_f) - \mathbf{P}_{\mathrm{dicho}} \bigr\| \le C_{\bar\delta}\, \bar\delta^{\,k}, \quad k \ge 0.
\]

\emph{(b) Stabilizing case.} If $|\lambda_{Nn+1}| > 1$, there exists $\bar H$ such that the closed-loop system \eqref{eq:cl-fixed} is exponentially stable for every $H \geq \bar H$.

\emph{(c) Non-stabilizing case.} If $|\lambda_{Nn+1}| < 1$, no solution of \eqref{eq:ol_NE_P_IH} is stabilizing, and there exists $\bar H$ such that the closed-loop system \eqref{eq:cl-fixed} is unstable for every $H \geq \bar H$.
\end{theorem}
\proofidea{subsec:app_proof_thm1}{The power-method iteration of Remark~\ref{rem:nonsep} converges to $\mathbf{P}_{\mathrm{dicho}}$ geometrically; parts (b) and (c) follow by continuity and from Lemma~\ref{lem:count}.}

The boundary case $|\lambda_{Nn+1}| = 1$ is not covered. The constant $C_{\bar\delta}$, and hence $\bar H$, depend on $\mathbf{Q}_f$ and are not known a priori, so Theorem~\ref{thm:rate}(b) does not indicate which horizon to choose. Section~\ref{subsec:main} addresses this issue: by adapting the terminal condition at every time step, the closed loop becomes exponentially stable for every horizon $H \geq 1$.

\subsection{Adaptive terminal condition} \label{subsec:main}

Proposition~\ref{prop:horizon} needs a long horizon only because the recursion must run long enough to approach $\mathbf{P}^\star$. With the adaptive terminal condition (line~\ref{line:adapt} of Algorithm~\ref{alg:rhg}), the recursion instead continues across time steps: $\mathbf{P}_f^{(t+1)} = f^H(\mathbf{P}_f^{(t)})$, so $\mathbf{P}_f^{(t)} = f^{tH}(\mathbf{Q}_f)$ and the closed loop is the linear time-varying system
\begin{equation} \label{eq:cl-growing}
x_{t+1} = A_{\mathrm{cl}}^{(t)} x_t, \qquad A_{\mathrm{cl}}^{(t)} := A_{\mathrm{cl}}\bigl(f^{(t+1)H-1}(\mathbf{Q}_f)\bigr).
\end{equation}
The problem solved at time $t$ thus has the same solution as the first $H$ steps of the game with terminal costs $\mathbf{Q}_f$ and horizon $(t+1)H$: the horizon grows by $H$ at every step, at the computational cost of a horizon $H$. For $N \geq 2$, the matrices $P_f^{i,(t)}$ are in general not symmetric, even if $\mathbf{Q}_f$ is, because $\Lambda(\mathbf{P})$ involves the matrices of all agents. They are therefore not terminal costs, and the problem solved at time $t$ is a variational inequality rather than a Nash equilibrium problem \citep[Remark~1]{benenati2025linear}. Under Assumption~\ref{ass:invertibility} it still has a unique solution, given by \eqref{eq:synthetic-feedback}-\eqref{eq:riccati-finite} with $\mathbf{P}_T = \mathbf{P}_f^{(t)}$.

\begin{corollary}[Adaptive terminal condition]
\label{cor:growing}
Under the hypotheses of Proposition~\ref{prop:horizon}, for every horizon $H \geq 1$ the matrices in \eqref{eq:cl-growing} satisfy $A_{\mathrm{cl}}^{(t)} \to A_\star := A_{\mathrm{cl}}(\mathbf{P}^\star)$ as $t \to \infty$, and the closed-loop system \eqref{eq:cl-growing} is uniformly exponentially stable, with decay rate $\gamma$ for every $\gamma \in (\rho(A_\star),1)$. If Assumptions~\ref{ass:A} and~\ref{ass:stabilizing_dichotomy} hold and $|\lambda_{Nn+1}| > 1$, these hypotheses hold with $\mathbf{P}^\star = \mathbf{P}_{\mathrm{dicho}}$, and for every $\bar\delta\in(\delta,1)$ there is $C'_{\bar\delta}>0$ such that $\| A_{\mathrm{cl}}^{(t)} - A_\star \| \le C'_{\bar\delta}\, \bar\delta^{\,Ht}$ for all $t \ge 0$.
\end{corollary}
\proofidea{subsec:app_proof_prop2}{A linear time-varying system whose matrices converge to a matrix with spectral radius smaller than one is uniformly exponentially stable; the bound on $A_{\mathrm{cl}}^{(t)}$ follows from Theorem~\ref{thm:rate}(a) and the local Lipschitz continuity of $A_{\mathrm{cl}}(\cdot)$.}

The adaptive terminal condition thus removes the need to know $\bar H$: every horizon $H \geq 1$ yields an exponentially stable closed loop, whereas with a fixed terminal condition a horizon $H < \bar H$ may yield an unstable one. Moreover, $A_{\mathrm{cl}}^{(t)} = A^{\mathrm{cl},(t+1)H}$, so by Proposition~\ref{prop:horizon} the matrices $A_{\mathrm{cl}}^{(t)}$ are stable as soon as $(t+1)H \geq \bar H$: the horizon therefore determines an upper bound on the number of initial time steps at which a non-Schur matrix may occur.

\section{Open loop versus linear state feedback} \label{sec:approx}

Section~\ref{sec:stability} shows two limitations of the open-loop receding horizon game: its stability guarantee requires a stabilizing dichotomic solution, and, from generic terminal costs, it approximates only the dichotomic equilibrium. We now investigate numerically whether they persist when, at each time step, the agents compute a linear state-feedback Nash equilibrium of the finite-horizon game instead. In games, the examples below indicate that they differ both in when their recursions converge (Section~\ref{subsec:independence}) and in the equilibria they reach (Section~\ref{subsec:welfare}), so the information structure is a design decision that affects both stability and the equilibrium approximated.

The feedback equilibrium is generated by a coupled recursion in the value matrices $\mathbf{P}_t$ and the gains $\mathbf{K}_t=(K_t^1,\dots,K_t^N)$\ifextended{} \eqref{eq:fb-P}-\eqref{eq:fb-K} (Appendix~\ref{app:fb})\else~\citep{salizzoni2025bridging}\fi, a different map from~\eqref{eq:riccati-finite}, with different fixed points~\citep{chiu2024extent, monti2023feedback}. In a feedback equilibrium, an agent anticipates that a deviation changes the future states and, through them, the future inputs of the others; in an open-loop one, it takes the others' input sequences as fixed. Proposition~\ref{prop:horizon} and Corollary~\ref{cor:growing} hold for the feedback recursion as well, since their proofs use only the convergence of the recursion and the continuity of the closed-loop matrix.

\begin{figure*}[ht]
\centering
    \includegraphics[width=0.8\textwidth]{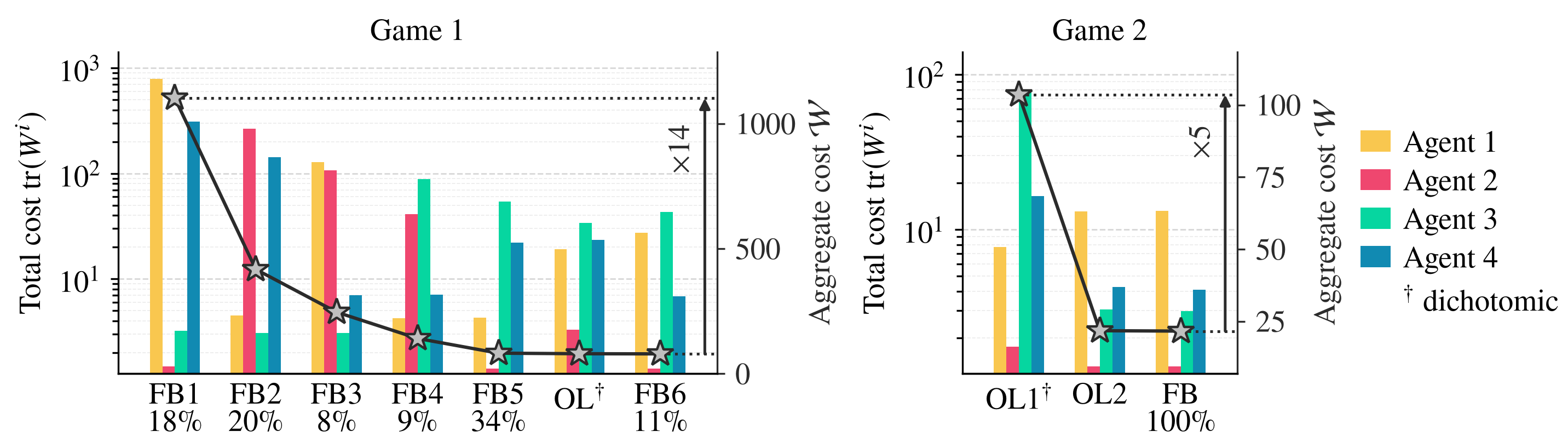}
\vspace{-0.2cm}   \caption{Nash equilibria of two four-agent LQ games: per-agent cost $\mathrm{tr}(W^i)$ (bars, log left axis) and aggregate cost $\mathcal{W}=\sum_i \operatorname{tr}(W^i)$ (stars, right axis). Percentages: fraction of sampled terminal costs from which the feedback recursion reaches each equilibrium. Shown are the dichotomic ($\dagger$) and the lowest-cost open-loop equilibria. \textbf{Game 1} (left): six open-loop equilibria, the dichotomic one of lowest cost; six feedback equilibria found. \textbf{Game 2} (right): three open-loop equilibria; one feedback equilibrium found.}
    \label{fig:example_fairness}
\end{figure*}

\subsection{Convergence of the open-loop and feedback Riccati recursions} \label{subsec:independence}

We consider four two-player games\ifextended{} (Table~\ref{tab:games})\else{} (parameters in the extended version)\fi, one per combination of convergence and non-convergence of the open-loop~\eqref{eq:riccati-finite} and feedback recursions, each initialized at $Q^{i}_f=Q^i$. Figure~\ref{fig:convergences} reports the residual $\|P^i_{t+1}-P^i_t\|_F$ along each recursion: all four combinations occur numerically, so either recursion may converge while the other does not, and when neither converges no guarantee is available. A non-convergent feedback recursion appears to approach a periodic sequence, as also observed in \citet{salizzoni2025bridging}, and the stability of the feedback receding horizon game then depends on $H$, as in Example~1. Unlike the open-loop recursion, a convergent feedback recursion reaches a stabilizing solution whenever $Q^i \succ 0$ for every agent \citep[Proposition 1]{salizzoni2025bridging}: in Example~2, where the open-loop game has no stabilizing solution, the feedback recursion converges, from every terminal cost we tested, to a stabilizing solution.

\subsection{Equilibria reached by the open-loop and feedback recursions} \label{subsec:welfare}

We compare the equilibria reached by the two recursions on two four-agent games\ifextended{} (Table~\ref{tab:games})\fi{} in which both converge to stabilizing solutions. Both games satisfy Assumption~\ref{ass:A} and the spectral and basin conditions of Assumption~\ref{ass:stabilizing_dichotomy} with $Q_f^i = Q^i$, with well-posedness checked numerically over $5000$ steps, and have $|\lambda_{Nn+1}| > 1$, with $\delta \approx 0.82$ and $\delta \approx 0.995$; up to this numerical check, Theorem~\ref{thm:rate} and Corollary~\ref{cor:growing} apply. In both formulations, the equilibrium is a linear law with gains independent of $x_0$, so the cost of agent $i$ is $x_0^\top W^i x_0$, where $W^i = Q^i + (K^i)^\top R^i K^i + A_{\mathrm{cl}}^\top W^i A_{\mathrm{cl}}$ for the gains $K^i$ and closed-loop matrix $A_{\mathrm{cl}}$ of the equilibrium; $W^i = P^i$ for feedback equilibria, whereas the open-loop costate matrices $P^i$ differ from $W^i$. We report $J^i_\infty := \operatorname{tr}(W^i)$, the expected cost for $\mathbb{E}[x_0 x_0^\top]=I$, and the aggregate cost $\mathcal{W} := \sum_{i} J^i_\infty$. The open-loop equilibria are all the stabilizing solutions of \eqref{eq:ol_NE_P_IH}, computed from the eigenvectors of $M_{\mathrm{Na}}$ \citep[Theorem~1]{freiling1999discrete}; the feedback ones are those reached from $100$ random terminal costs, so others may exist\ifextended{} (details in Appendix~\ref{app:fb})\fi.

In Game~1 (Fig.~\ref{fig:example_fairness}, left), the dichotomic equilibrium, the only open-loop one reached from generic terminal costs, has the lowest aggregate cost of the six open-loop equilibria and outperforms four of the six feedback equilibria found; feedback equilibria 5 and 6 match its aggregate cost but distribute it across the agents very differently. Game~2 (Fig.~\ref{fig:example_fairness}, right) shows the opposite failure mode: the open-loop recursion reaches only the dichotomic equilibrium (OL1), whose cost is high, while the lowest-cost open-loop equilibrium (OL2) is not reached from generic terminal costs, and its non-symmetric matrices are not terminal costs. The only feedback equilibrium found recovers this low cost, slightly outperforming even the best open-loop one. Neither formulation dominates. The open-loop receding horizon game comes with the guarantees of Section~\ref{sec:stability} but, from generic terminal costs, approximates only the dichotomic equilibrium, whatever its cost, and the horizon affects only how fast it is approached. The feedback one can reach several equilibria, better or worse, but without a convergence result comparable to Theorem~\ref{thm:rate}.

\section{Conclusions} \label{sec:conclusions}

\begin{mkpart}
For open-loop LQ receding horizon games, a longer horizon need not stabilize the closed loop, but it does when the game is dichotomically separable and its dichotomic solution is stabilizing; an adaptive terminal condition then makes any horizon sufficient. Our examples indicate that the open-loop and feedback formulations differ both in when their recursions converge and in the equilibria they reach. The main open direction is the extension to constrained games whose generalized Nash equilibrium does not decompose into the unconstrained equilibrium plus a constraint-induced term.
\end{mkpart}

\bibliography{ref}

\begin{thebibliography}{19}
\providecommand{\natexlab}[1]{#1}
\providecommand{\url}[1]{\texttt{#1}}
\providecommand{\urlprefix}{URL }
\expandafter\ifx\csname urlstyle\endcsname\relax
  \providecommand{\doi}[1]{doi:\discretionary{}{}{}#1}\else
  \providecommand{\doi}{doi:\discretionary{}{}{}\begingroup
  \urlstyle{rm}\Url}\fi

\bibitem[{Ba{\c{s}}ar and Olsder(1999)}]{basar1999dynamic}
Ba{\c{s}}ar, T. and Olsder, G.J. (1999).
\newblock \emph{Dynamic Noncooperative Game Theory}.
\newblock SIAM, 2nd edition.

\bibitem[{Benenati and Grammatico(2025)}]{benenati2025linear}
Benenati, E. and Grammatico, S. (2025).
\newblock Linear-quadratic dynamic games as receding-horizon variational
  inequalities.
\newblock \emph{IEEE Transactions on Automatic Control}.

\bibitem[{Chiu et~al.(2024)Chiu, Li, Bhatt, and Mehr}]{chiu2024extent}
Chiu, C.Y., Li, J., Bhatt, M., and Mehr, N. (2024).
\newblock To what extent do open-loop and feedback nash equilibria diverge in
  general-sum linear quadratic dynamic games?
\newblock \emph{IEEE Control Systems Letters}.

\bibitem[{Fisac et~al.(2019)Fisac, Bronstein, Stefansson, Sadigh, Sastry, and
  Dragan}]{fisac2019hierarchical}
Fisac, J.F., Bronstein, E., Stefansson, E., Sadigh, D., Sastry, S.S., and
  Dragan, A.D. (2019).
\newblock {Hierarchical game-theoretic planning for autonomous vehicles}.
\newblock In \emph{2019 International conference on robotics and automation
  (ICRA)}, 9590--9596. IEEE.

\bibitem[{Freiling et~al.(1999)Freiling, Jank, and
  Abou-Kandil}]{freiling1999discrete}
Freiling, G., Jank, G., and Abou-Kandil, H. (1999).
\newblock Discrete time riccati equations in open loop nash and stackelberg
  games.
\newblock \emph{European journal of control}, 5(1), 56--66.

\bibitem[{Fridovich-Keil et~al.(2020)Fridovich-Keil, Ratner, Peters, Dragan,
  and Tomlin}]{fridovichkeil2020efficient}
Fridovich-Keil, D., Ratner, E., Peters, L., Dragan, A.D., and Tomlin, C.J.
  (2020).
\newblock Efficient iterative linear-quadratic approximations for nonlinear
  multi-player general-sum differential games.
\newblock In \emph{IEEE International Conference on Robotics and Automation
  (ICRA)}, 1475--1481.

\bibitem[{Hall et~al.(2025)Hall, Belgioioso, D{\"o}rfler, and
  Liao-McPherson}]{hall2025stability}
Hall, S., Belgioioso, G., D{\"o}rfler, F., and Liao-McPherson, D. (2025).
\newblock Stability certificates for receding horizon games.
\newblock \emph{IEEE Transactions on Automatic Control}.

\bibitem[{Hall et~al.(2022)Hall, Belgioioso, Liao-McPherson, and
  Dörfler}]{hall2022receding}
Hall, S., Belgioioso, G., Liao-McPherson, D., and Dörfler, F. (2022).
\newblock Receding horizon games with coupling constraints for demand-side
  management.
\newblock In \emph{2022 IEEE 61st Conference on Decision and Control (CDC)},
  3795--3800.
\newblock \doi{10.1109/CDC51059.2022.9992497}.

\bibitem[{Horn and Johnson(2012)}]{horn2012matrix}
Horn, R.A. and Johnson, C.R. (2012).
\newblock \emph{Matrix analysis}.
\newblock Cambridge university press.

\bibitem[{Jadbabaie et~al.(2001)Jadbabaie, Yu, and
  Hauser}]{jadbabaie2001unconstrained}
Jadbabaie, A., Yu, J., and Hauser, J. (2001).
\newblock Unconstrained receding-horizon control of nonlinear systems.
\newblock \emph{IEEE Transactions on Automatic Control}, 46(5), 776--783.

\bibitem[{Kirsch et~al.(2025)Kirsch, Salizzoni, Gorecki, and
  Kamgarpour}]{kirsch2025distributed}
Kirsch, N., Salizzoni, G., Gorecki, T., and Kamgarpour, M. (2025).
\newblock A distributed game theoretic approach for optimal battery use in an
  energy community.
\newblock \emph{ACM SIGENERGY Energy Informatics Review}, 4(4), 207--213.

\bibitem[{Mayne et~al.(2000)Mayne, Rawlings, Rao, and
  Scokaert}]{mayne2000constrained}
Mayne, D.Q., Rawlings, J.B., Rao, C.V., and Scokaert, P.O.M. (2000).
\newblock Constrained model predictive control: Stability and optimality.
\newblock \emph{Automatica}, 36(6), 789--814.

\bibitem[{Monti et~al.(2023)Monti, Nortmann, Mylvaganam, and
  Sassano}]{monti2023feedback}
Monti, A., Nortmann, B., Mylvaganam, T., and Sassano, M. (2023).
\newblock {Feedback and Open-Loop Nash Equilibria for {LQ} Infinite-Horizon
  Discrete-Time Dynamic Games}.

\bibitem[{Primbs and Nevisti{\'c}(2000)}]{primbs2000feasibility}
Primbs, J.A. and Nevisti{\'c}, V. (2000).
\newblock Feasibility and stability of constrained finite receding horizon
  control.
\newblock \emph{Automatica}, 36(7), 965--971.

\bibitem[{Rawlings et~al.(2017)Rawlings, Mayne, and Diehl}]{rawlings2017model}
Rawlings, J.B., Mayne, D.Q., and Diehl, M.M. (2017).
\newblock \emph{Model Predictive Control: Theory, Computation, and Design}.
\newblock Nob Hill Publishing, 2nd edition.

\bibitem[{Reddy and Zaccour(2015)}]{reddy2015open}
Reddy, P.V. and Zaccour, G. (2015).
\newblock Open-loop nash equilibria in a class of linear-quadratic difference
  games with constraints.
\newblock \emph{IEEE Transactions on Automatic Control}, 60(9), 2559--2564.

\bibitem[{Ren et~al.(2025)Ren, Salizzoni, G{\"u}rsoy, and
  Kamgarpour}]{ren2025chance}
Ren, K., Salizzoni, G., G{\"u}rsoy, M.E., and Kamgarpour, M. (2025).
\newblock Chance-constrained linear quadratic gaussian games for multi-robot
  interaction under uncertainty.
\newblock \emph{IEEE Control Systems Letters}, 9, 2061--2066.

\bibitem[{Salizzoni et~al.(2025{\natexlab{a}})Salizzoni, Hall, and
  Kamgarpour}]{salizzoni2025bridging}
Salizzoni, G., Hall, S., and Kamgarpour, M. (2025{\natexlab{a}}).
\newblock Bridging finite and infinite-horizon nash equilibria in linear
  quadratic games.
\newblock \emph{arXiv preprint arXiv:2508.20675}.

\bibitem[{Salizzoni et~al.(2025{\natexlab{b}})Salizzoni, Ouhamma, and
  Kamgarpour}]{salizzoni2024nash}
Salizzoni, G., Ouhamma, R., and Kamgarpour, M. (2025{\natexlab{b}}).
\newblock Nash equilibria in scalar discrete-time linear quadratic games.
\newblock In \emph{2025 European Control Conference (ECC)}, 2416--2421. IEEE.

\end{thebibliography}

\ifextended
\appendix
\section{Feedback recursion and numerical details} \label{app:fb}

\begin{figure}[ht]
    \centering
    \hspace*{-0.1cm}
    \includegraphics[width=0.95\linewidth]{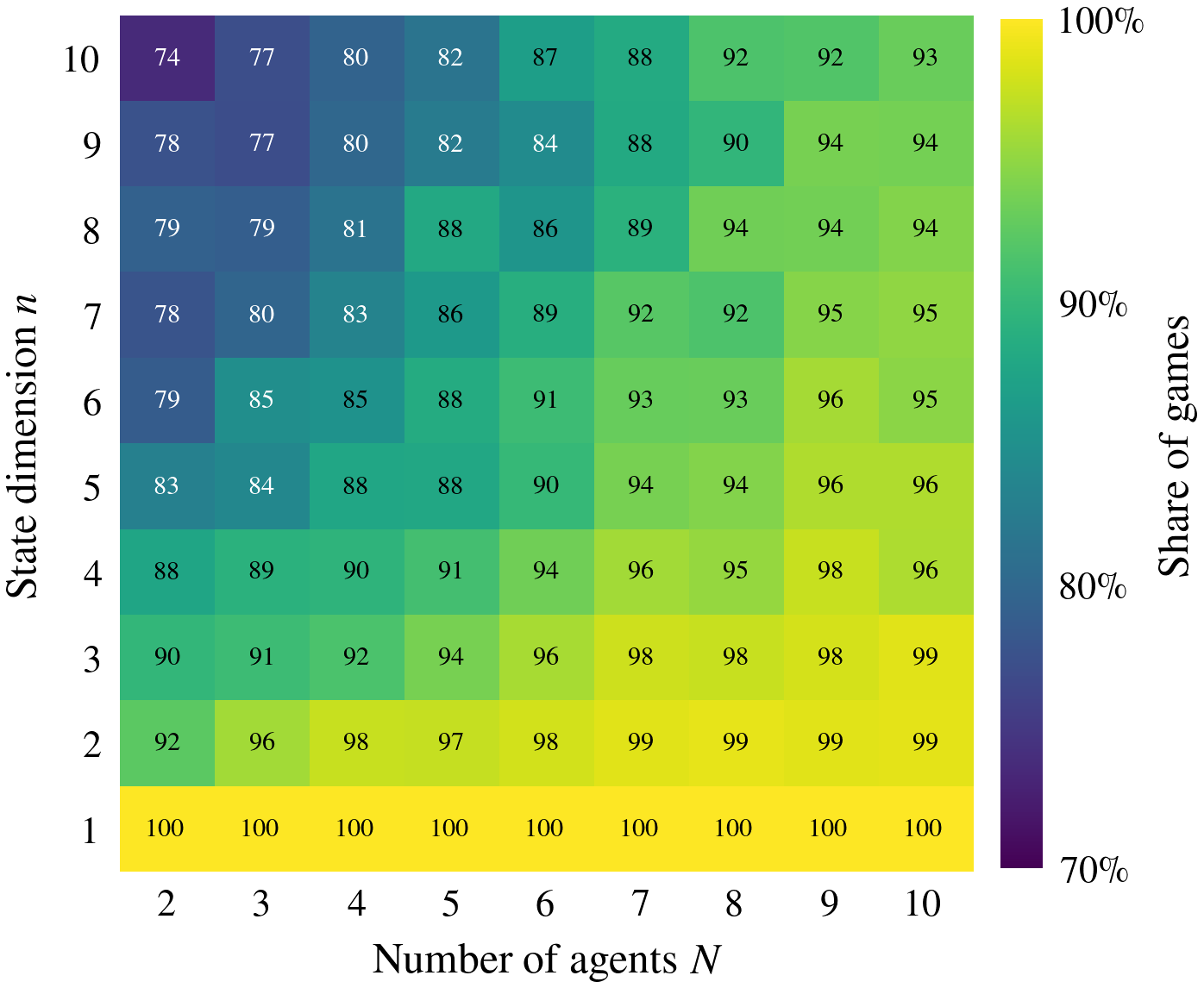}
    \caption{Percentage of dichotomic games among randomly sampled LQ games. \new{For each pair $(n,N)$, $1000$ games were sampled with $m^i = n$, $A = G + 0.1 I$, $B^i$ with independent standard Gaussian entries (resampled until $(A,[B^1,\dots,B^N])$ is stabilizable), and $Q^i, R^i = M^\top M + 0.1 I$, where $G$ and $M$ have independent standard Gaussian entries; a game counts as dichotomic if $M_{\mathrm{Na}}$ is dichotomically separable and $X$ is invertible.} \mk{These are the structural conditions of Assumption~\ref{ass:stabilizing_dichotomy}; the conditions on the terminal cost are not checked.} The fraction is $100\%$ for $n = 1$ and decreases with the state dimension, down to about $75\%$ for $n = 10$ and $N = 2$.}
    \label{fig:dichotomic}
\end{figure}

The linear state-feedback equilibrium of the finite-horizon game is generated by the coupled recursion in the value matrices $\mathbf{P}_t=(P_t^1,\dots,P_t^N)$ and gains $\mathbf{K}_t=(K_t^1,\dots,K_t^N)$: for $i\in\{1,\dots,N\}$,
\begin{align}
P_t^i &= Q^i + (F_t)^\top P_{t+1}^i F_t
+ (K_t^i)^\top R^i K_t^i, \label{eq:fb-P}\\
R^i K_t^i &+ \sum_{j=1}^N (B^i)^\top P_{t+1}^i B^j K_t^j
= (B^i)^\top P_{t+1}^i A, \label{eq:fb-K}
\end{align}
where $F_t := A - \sum_{j = 1}^N B^j K_t^j$ is the closed-loop system dynamics \citep{salizzoni2025bridging}.

\textit{Numerical details of Section~\ref{subsec:welfare}.} The feedback equilibria are those reached by the feedback recursion, with horizon $200$ and tolerance $10^{-6}$, from $100$ terminal costs $Q_f^i = c_i (M_i^\top M_i + 0.01 I)$, with $M_i$ having independent standard Gaussian entries and $c_i$ uniform on $[0,10]$. The open-loop equilibria were computed by enumerating all choices of $n$ eigenvectors of $M_{\mathrm{Na}}$, as in \eqref{eq:X}, and keeping those with invertible upper block, real matrices $P^i$, invertible $\Lambda(\mathbf{P})$, and $\rho(A_{\mathrm{cl}}(\mathbf{P})) < 1$. In both games this enumeration is exhaustive, since $M_{\mathrm{Na}}$ is diagonalizable and its only repeated eigenvalues are those of $A$, whose eigenvectors have zero upper block.

\begin{table*}[ht]
\centering
\caption{Parameters of all the games: two-player games of Examples~1 and~2 and of Fig.~\ref{fig:convergences} (top), and four-agent games of Fig.~\ref{fig:example_fairness} (bottom, rounded to three decimals). In all games $n = 2$ and $m^i = 1$. \new{For the two-player games, the last row gives the moduli of the eigenvalues of $M_{\mathrm{Na}}$; in the games whose open-loop recursion does not converge, $\lambda_4$ and $\lambda_5$ are complex conjugates (Remark~\ref{rem:nonsep}).} The terminal costs are $Q_f^1 = \mathrm{diag}(2,1)$ and $Q_f^2 = 2I$ for Example~1, and $Q_f^i = Q^i$ for Example~2 and Fig.~\ref{fig:convergences}.}
\label{tab:games}
\setlength{\arraycolsep}{1.5pt}\renewcommand{\arraystretch}{1.1}\scriptsize
\begin{tabular}{c c c c c c c}
\hline\hline\noalign{\vspace{0.8ex}}
 & \shortstack{Example 1} & \shortstack{Example 2} & \shortstack{OL yes\\FB yes} & \shortstack{OL yes\\FB no} & \shortstack{OL no\\FB yes} & \shortstack{OL no\\FB no} \\[1.2ex]\hline\noalign{\vspace{0.8ex}}
$A$ & $\begin{bmatrix}-1.2 & -0.1\\ 2.9 & -0.7\end{bmatrix}$ & $\begin{bmatrix}0.3 & 0.1\\ 0.3 & 0.5\end{bmatrix}$ & $\begin{bmatrix}-1.6 & -0.2\\ -8.5 & 6.7\end{bmatrix}$ & $\begin{bmatrix}-4.0 & -1.8\\ -10.0 & 7.4\end{bmatrix}$ & $\begin{bmatrix}-1.7 & 2.1\\ 3.3 & 2.6\end{bmatrix}$ & $\begin{bmatrix}-0.7 & -2.5\\ 1.2 & 1.7\end{bmatrix}$ \\[2.2ex]
$B^1$ & $\begin{bmatrix}-1.3\\ 1.0\end{bmatrix}$ & $\begin{bmatrix}-0.6\\ 0.5\end{bmatrix}$ & $\begin{bmatrix}-1.8\\ -0.8\end{bmatrix}$ & $\begin{bmatrix}-1.7\\ -0.1\end{bmatrix}$ & $\begin{bmatrix}-1.5\\ -0.3\end{bmatrix}$ & $\begin{bmatrix}0.9\\ -0.9\end{bmatrix}$ \\[2.2ex]
$B^2$ & $\begin{bmatrix}2.7\\ -0.3\end{bmatrix}$ & $\begin{bmatrix}0.7\\ -1.6\end{bmatrix}$ & $\begin{bmatrix}0.5\\ -1.2\end{bmatrix}$ & $\begin{bmatrix}-1.3\\ -2.0\end{bmatrix}$ & $\begin{bmatrix}0.4\\ 0.6\end{bmatrix}$ & $\begin{bmatrix}-1.7\\ 0.5\end{bmatrix}$ \\[2.2ex]
$Q^1$ & $\begin{bmatrix}2.8 & 0.6\\ 0.6 & 1.8\end{bmatrix}$ & $\begin{bmatrix}0.2 & -0.5\\ -0.5 & 4.5\end{bmatrix}$ & $\begin{bmatrix}1.5 & 2.2\\ 2.2 & 6.2\end{bmatrix}$ & $\begin{bmatrix}0.1 & -0.1\\ -0.1 & 0.5\end{bmatrix}$ & $\begin{bmatrix}2.3 & 1.5\\ 1.5 & 1.2\end{bmatrix}$ & $\begin{bmatrix}2.3 & -0.3\\ -0.3 & 1.4\end{bmatrix}$ \\[2.2ex]
$Q^2$ & $\begin{bmatrix}5.5 & -2.8\\ -2.8 & 1.7\end{bmatrix}$ & $\begin{bmatrix}2.6 & -1.7\\ -1.7 & 1.3\end{bmatrix}$ & $\begin{bmatrix}0.4 & -0.4\\ -0.4 & 1.7\end{bmatrix}$ & $\begin{bmatrix}0.7 & -0.4\\ -0.4 & 0.4\end{bmatrix}$ & $\begin{bmatrix}1.6 & -2.1\\ -2.1 & 3.7\end{bmatrix}$ & $\begin{bmatrix}3.6 & -3.7\\ -3.7 & 4.3\end{bmatrix}$ \\[2.2ex]
$R^1$ & $1.6$ & $1.0$ & $0.1$ & $0.2$ & $1.2$ & $0.4$ \\[2.2ex]
$R^2$ & $0.4$ & $0.9$ & $1.5$ & $0.4$ & $0.2$ & $0.2$ \\[2.2ex]
\new{$|\lambda_i(M_{\mathrm{Na}})|$} & \new{\shortstack{0.02, 0.18, 1.72\\ 1.86, 1.86, 60.2}} & \new{\shortstack{0.02, 0.55, 0.55\\ 0.55, 0.76, 56.6}} & \new{\shortstack{0.01, 0.08, 1.82\\ 7.06, 11.8, 151}} & \new{\shortstack{0.10, 0.15, 5.63\\ 6.33, 9.01, 9.57}} & \new{\shortstack{0.17, 0.29, 3.25\\ 3.28, 3.28, 6.55}} & \new{\shortstack{0.01, 0.27, 1.70\\ 1.95, 1.95, 74.1}} \\[1.2ex]
\hline\hline
\end{tabular}
\vspace{1.5ex}

\begin{tabular}{c c c c c c c}
\hline\hline\noalign{\vspace{0.8ex}}
 & $A$ & & agent 1 & agent 2 & agent 3 & agent 4 \\[0.8ex]\hline\noalign{\vspace{0.8ex}}
Game 1 & $\begin{bmatrix}-2.928 & -6.958\\ -6.935 & 0.977\end{bmatrix}$ & $B^i$ & $\begin{bmatrix}-1.102\\ 0.508\end{bmatrix}$ & $\begin{bmatrix}-1.905\\ 0.165\end{bmatrix}$ & $\begin{bmatrix}2.281\\ 0.747\end{bmatrix}$ & $\begin{bmatrix}2.341\\ -0.689\end{bmatrix}$ \\[2.2ex]
 & & $Q^i$ & $\begin{bmatrix}3.086 & -0.498\\ -0.498 & 1.069\end{bmatrix}$ & $\begin{bmatrix}0.274 & 0.088\\ 0.088 & 1.066\end{bmatrix}$ & $\begin{bmatrix}0.248 & 0.321\\ 0.321 & 2.338\end{bmatrix}$ & $\begin{bmatrix}0.244 & 0.912\\ 0.912 & 5.865\end{bmatrix}$ \\[2.2ex]
 & & $R^i$ & $0.551$ & $0.866$ & $1.779$ & $0.821$ \\[1.6ex]\hline\noalign{\vspace{0.8ex}}
Game 2 & $\begin{bmatrix}1.021 & 1.232\\ -2.945 & -10.392\end{bmatrix}$ & $B^i$ & $\begin{bmatrix}-0.199\\ -2.202\end{bmatrix}$ & $\begin{bmatrix}0.693\\ -0.093\end{bmatrix}$ & $\begin{bmatrix}0.778\\ 0.498\end{bmatrix}$ & $\begin{bmatrix}0.826\\ -0.513\end{bmatrix}$ \\[2.2ex]
 & & $Q^i$ & $\begin{bmatrix}4.920 & 0.241\\ 0.241 & 0.470\end{bmatrix}$ & $\begin{bmatrix}0.474 & 0.460\\ 0.460 & 0.739\end{bmatrix}$ & $\begin{bmatrix}0.854 & 0.554\\ 0.554 & 1.763\end{bmatrix}$ & $\begin{bmatrix}1.609 & 0.397\\ 0.397 & 0.390\end{bmatrix}$ \\[2.2ex]
 & & $R^i$ & $0.289$ & $3.982$ & $5.641$ & $0.362$ \\[1.0ex]
\hline\hline
\end{tabular}
\end{table*}

\section{Proof of Lemma~\ref{lem:count}} \label{subsec:app_proof_lem1}

A solution $\mathbf{P}$ is stabilizing if and only if the $n$ eigenvalues it selects have modulus larger than one, which is impossible if $\nu < n$. If $\nu = n$, an invariant subspace on which $M_{\mathrm{Na}}$ has only eigenvalues of modulus larger than one is contained in, and hence equal to, the $n$-dimensional sum of the generalized eigenspaces of these eigenvalues, which determines $\mathbf{P}$.

\section{Proof of Proposition~\ref{prop:horizon}} \label{subsec:app_proof_prop1}

By \eqref{eq:cl-fixed}, $A^{\mathrm{cl},H} = A_{\mathrm{cl}}(f^{H-1}(\mathbf{Q}_f))$, and by hypothesis $f^{H-1}(\mathbf{Q}_f) \to \mathbf{P}^\star$ as $H\to\infty$. Since $\mathbf{P}^\star$ solves \eqref{eq:ol_NE_P_IH}, it belongs to $\mathcal{D}$, where $A_{\mathrm{cl}}(\cdot)$ is continuous. Hence $A^{\mathrm{cl},H} \to A_{\mathrm{cl}}(\mathbf{P}^\star)$ and, by continuity of the spectral radius, $\rho(A^{\mathrm{cl},H}) \to \rho(A_{\mathrm{cl}}(\mathbf{P}^\star)) < 1$. Thus there is $\bar{H}$ with $\rho(A^{\mathrm{cl},H}) < 1$ for all $H \ge \bar H$, and since the system \eqref{eq:cl-fixed} is time invariant, it is exponentially stable.

\section{Proof of Theorem~\ref{thm:rate}} \label{subsec:app_proof_thm1}

We identify $\mathbf{P}$ with the matrix $\bar P \in \mathbb{R}^{Nn \times n}$ obtained by stacking $P^1, \dots, P^N$, and we write $[\,I; \bar P\,] \in \mathbb{R}^{(N+1)n \times n}$ for the stack of $I$ and $\bar P$. Similarly, $\bar Q_f$ and $\Psi$ denote the stacks of $Q_f^1, \dots, Q_f^N$ and of $\Psi_1, \dots, \Psi_N$. A direct computation from \eqref{eq:f} gives, for every $\mathbf{Y} \in \mathcal{D}$,
\begin{equation} \label{eq:lft}
M_{\mathrm{Na}} \begin{bmatrix} I \\ \bar Y \end{bmatrix} = \begin{bmatrix} I \\ \overline{f(\mathbf{Y})} \end{bmatrix} A^{-1}\Lambda(\mathbf{Y}).
\end{equation}

\emph{(a)} Let $M_{\mathrm{Na}} V = V J$ be a Jordan factorization with the eigenvalues ordered by increasing modulus. By dichotomic separability we can split $J=\mathrm{diag}(J_-,J_+)$ and $V=[\,V_-\ V_+]$, with $J_+$ collecting the $n$ eigenvalues of largest modulus, so that, by \eqref{eq:X}, $V_+$ is the stack of $X$ and $\Psi$. Let $C=V^{-1}[\,I;\bar Q_f]$, partitioned as $C=[\,C_-;C_+]$. \new{By Assumption~\ref{ass:stabilizing_dichotomy}, $\mathbf{Q}_f \in \mathrm{GB}(\mathbf{P}_{\mathrm{dicho}})$, that is, $C_+$ is invertible, and $f^k(\mathbf{Q}_f) \in \mathcal{D}$ for all $k$. Hence} \eqref{eq:lft} and induction give
\[
W(k) := M_{\mathrm{Na}}^k \begin{bmatrix} I \\ \bar Q_f \end{bmatrix} = \begin{bmatrix} I \\ \overline{f^k(\mathbf{Q}_f)} \end{bmatrix} Z_k ,
\]
with $Z_k$ invertible. On the other hand, $W(k) = V J^k C = V_- J_-^{\,k} C_- + V_+ J_+^{\,k} C_+$ and, since $J_+$ and $C_+$ are invertible,
\begin{align*}
    &W(k)\, C_+^{-1} J_+^{-k} = V_+ + V_- E(k),\\
    &E(k) := J_-^{\,k} C_- C_+^{-1} J_+^{-k} .
\end{align*}
Using $\|J_-^{\,k}\|\le p(k)\,|\lambda_{Nn}|^{\,k}$ and $\|J_+^{-k}\|\le q(k)\,|\lambda_{Nn+1}|^{-k}$ for polynomials $p,q$ (from the Jordan blocks), for every $\bar\delta\in(\delta,1)$ there is a constant $c_{\bar\delta}$ with $\|E(k)\| \le c_{\bar\delta}\,\bar\delta^{\,k}$. Denote by $X_-(k)$ and $\Psi_-(k)$ the upper $n \times n$ block and the lower $Nn \times n$ block of $V_- E(k)$. Comparing the two expressions of $W(k)$, the matrix $X + X_-(k) = Z_k C_+^{-1} J_+^{-k}$ is invertible and $\overline{f^k(\mathbf{Q}_f)} = (\Psi + \Psi_-(k))(X + X_-(k))^{-1}$. Since $\bar P_{\mathrm{dicho}} = \Psi X^{-1}$,
\[
\overline{f^k(\mathbf{Q}_f)} - \bar P_{\mathrm{dicho}} = \bigl(\Psi_-(k) - \bar P_{\mathrm{dicho}} X_-(k)\bigr)\bigl(X + X_-(k)\bigr)^{-1}.
\]
Let $k_0$ be such that $\|X^{-1}\| \|X_-(k)\| \le 1/2$ for all $k \ge k_0$. Then $\|(X + X_-(k))^{-1}\| \le 2\|X^{-1}\|$ and, for $k \ge k_0$,
\[
\bigl\|f^{\,k}(\mathbf{Q}_f)-\mathbf{P}_{\mathrm{dicho}}\bigr\|
\le 2\|X^{-1}\| (1 + \|\bar P_{\mathrm{dicho}}\|) \|V_-\|\, c_{\bar\delta}\,\bar\delta^{\,k}.
\]
The finitely many terms with $k < k_0$ are absorbed in the constant $C_{\bar\delta}$.

\new{\emph{(b), (c)} The top block of $M_{\mathrm{Na}} V_+ = V_+ J_+$ reads $A^{-1}(X + \sum_{j} S^j \Psi_j) = X J_+$, so $\Lambda(\mathbf{P}_{\mathrm{dicho}}) = A X J_+ X^{-1}$ is invertible and $\mathbf{P}_{\mathrm{dicho}} \in \mathcal{D}$. By \citet[Theorem~1]{freiling1999discrete}, the eigenvalues of $A_\star$ are the inverses of $\lambda_{Nn+1}, \dots, \lambda_{(N+1)n}$, so $\rho(A_\star) = 1/|\lambda_{Nn+1}|$. By (a), $f^{H-1}(\mathbf{Q}_f) \to \mathbf{P}_{\mathrm{dicho}} \in \mathcal{D}$ as $H \to \infty$, and, as in the proof of Proposition~\ref{prop:horizon}, $\rho(A^{\mathrm{cl},H}) \to \rho(A_\star)$. If $|\lambda_{Nn+1}| > 1$, then $\rho(A_\star) < 1$ and (b) is Proposition~\ref{prop:horizon} with $\mathbf{P}^\star = \mathbf{P}_{\mathrm{dicho}}$. If $|\lambda_{Nn+1}| < 1$, then $\rho(A_\star) > 1$, so $\rho(A^{\mathrm{cl},H}) > 1$ for all $H$ large enough. Moreover, only the $n-1$ eigenvalues $\lambda_{Nn+2}, \dots, \lambda_{(N+1)n}$ can have modulus larger than one, so $\nu < n$ and, by Lemma~\ref{lem:count}, no solution is stabilizing.}

\section{Proof of Corollary~\ref{cor:growing}} \label{subsec:app_proof_prop2}

Since $A_{\mathrm{cl}}^{(t)} = A_{\mathrm{cl}}(f^{(t+1)H-1}(\mathbf{Q}_f))$, the continuity argument of Appendix~\ref{subsec:app_proof_prop1} gives $A_{\mathrm{cl}}^{(t)} \to A_\star$ as $t \to \infty$. Fix $\gamma\in(\rho(A_\star),1)$. As $\rho(A_\star)$ is the infimum of the induced norms of $A_\star$, there exist an induced norm $\|\cdot\|_\ast$ and $\gamma_0\in(\rho(A_\star),\gamma)$ with $\|A_\star\|_\ast\le\gamma_0$ \citep[Lemma~5.6.10]{horn2012matrix}. Since $A_{\mathrm{cl}}^{(t)}-A_\star\to 0$, there is $\tau\ge 0$ with $\|A_{\mathrm{cl}}^{(t)}-A_\star\|_\ast\le\gamma-\gamma_0$, and hence $\|A_{\mathrm{cl}}^{(t)}\|_\ast \le \gamma$, for all $t\ge \tau$. \new{Let $\Phi(t,s) := A_{\mathrm{cl}}^{(t-1)} \cdots A_{\mathrm{cl}}^{(s)}$ for $t > s$, $\Phi(s,s) := I$, be the transition matrix of \eqref{eq:cl-growing}, and let $C_\ast := \max_{0 \le s \le r \le \tau} \|\Phi(r,s)\|_\ast\gamma^{-(r-s)}$, which is finite because the matrices are well defined. For $t \ge s \ge 0$, write $r := \min\{\max\{s,\tau\}, t\}$, so that $s \le r \le t$, the time steps from $s$ to $r$ are before $\tau$, and those from $r$ to $t$ are after it. Then $\|\Phi(t,s)\|_\ast \le \|\Phi(t,r)\|_\ast \|\Phi(r,s)\|_\ast \le \gamma^{t-r} \cdot C_\ast \gamma^{r-s} = C_\ast \gamma^{t-s}$, where $\|\Phi(r,s)\|_\ast \le C_\ast\gamma^{r-s}$ holds by definition of $C_\ast$ if $s \le \tau$, and trivially with $r = s$ otherwise.} By the equivalence of norms on $\mathbb{R}^n$, the same bound holds in any norm with a different constant, uniformly in the initial time \new{$s$}.

\new{Under Assumptions~\ref{ass:A} and~\ref{ass:stabilizing_dichotomy} with $|\lambda_{Nn+1}| > 1$, Theorem~\ref{thm:rate}(a) and (b) give the hypotheses of Proposition~\ref{prop:horizon} with $\mathbf{P}^\star = \mathbf{P}_{\mathrm{dicho}}$.} Finally, $A_{\mathrm{cl}}(\cdot)$ is locally Lipschitz at $\mathbf{P}_{\mathrm{dicho}}$ with some constant $L$, so Theorem~\ref{thm:rate}(a) with $k = (t+1)H-1$ gives $\|A_{\mathrm{cl}}^{(t)}-A_\star\|\le L\,C_{\bar\delta}\,
\bar\delta^{\,(t+1)H-1} \le L\,C_{\bar\delta}\,\bar\delta^{\,Ht}$ for $t$ large enough, and the remaining terms are absorbed in the constant $C'_{\bar\delta}$.

\fi 

\end{document}